\documentclass[11pt,a4paper]{article}
\usepackage{amsmath,amssymb,amsthm,graphicx,float}
\usepackage[left=24mm,right=24mm,top=20mm,bottom=20mm]{geometry}
\usepackage[hidelinks]{hyperref}
\newtheorem{proposition}{Proposition}
\newcommand{\Tr}{\operatorname{Tr}}
\title{Counterexamples to the girth conjecture\\
for stepwise transmission irregular graphs}
\author{A. A. Dobrynin\\[2pt]
\small Sobolev Institute of Mathematics, Siberian Branch of the\\
\small Russian Academy of Sciences, Novosibirsk, 630090, Russia\\
\small email: \texttt{dobr@math.nsc.ru}}
\date{}
\makeatletter
\def\@maketitle{%
  \newpage
  \begin{center}%
    {\LARGE \@title\par}%
    \vskip .65em%
    {\large
      \lineskip .5em%
      \begin{tabular}[t]{c}\@author\end{tabular}\par}%
  \end{center}%
  \par}
\makeatother
\begin{document}
\maketitle
\begin{abstract}
The transmission of a vertex in a connected graph is the sum of its
distances to all vertices of the graph. A graph is stepwise transmission
irregular (STI) if the transmissions of the endpoints of every edge
differ by one.
The girth conjecture states that every STI graph of order greater than 3
has girth 4. We disprove this conjecture by constructing two
STI graphs of order 399 with girths 6 and 8.
We show that the sufficient conditions of Al-Yakoob and Stevanovi\'c
for obtaining an STI graph by adding a vertex to a transmission-regular
graph are also necessary, and use these conditions to construct
a new infinite family of STI graphs.
\end{abstract}


\section{Introduction}
All graphs considered are simple, undirected, and connected.
Let $V(G)$ and $E(G)$ be the vertex and edge sets of a graph $G$,
respectively. The diameter $\operatorname{diam}(G)$ of a graph $G$ is the maximum distance between its vertices. The transmission of a vertex $v$ is
$\Tr_G(v)=\sum_{u\in V(G)}d_G(v,u)$, where $d_G(v,u)$ is the
distance between $v$ and $u$.
The sum of the transmissions of all vertices is twice the Wiener
index $W(G)$, which is used as a descriptor of molecular graphs in mathematical
and theoretical chemistry~\cite{GP,T}.
A graph is called \emph{transmission-regular} if all its vertices have the same transmission.
The number of distinct vertex transmissions is the \emph{Wiener
complexity}, originally called the Wiener dimension~\cite{AAKS}.
Graphs with pairwise distinct vertex transmissions were studied by
Pachter~\cite{Pachter} under the name \emph{status injective graphs}.
Alizadeh and Klav\v{z}ar~\cite{AKti} studied them as
\emph{transmission irregular graphs} (TI graphs), whose Wiener
complexity equals their order.
Dobrynin constructed infinite families of TI trees of even
order~\cite{DTrees} and of 2-connected TI graphs~\cite{DTwoJAIM}.
Other families of TI trees and graphs have been constructed
in~\cite{ASStarlike,DTwo,XKFamilies}.
Xu, Tian, and Klav\v{z}ar~\cite{XTK} constructed TI chemical trees of every
odd order $n\ge7$. For every odd order $n\ge7$ and almost all even orders,
Damnjanovi\'c, A.~Xu, and K.~Xu~\cite{DXX} proved that the TI tree with
maximum Wiener index is unique and is a chemical tree.
Infinite families of cubic and quartic TI graphs are known~\cite{BDQuartic,DCubic}.
In particular, cubic TI graphs exist for every even order $n\ge22$~\cite{BDCubic}.
Dobrynin and Vesnin~\cite{DV} showed that there are no TI fullerene graphs of order at most 232
and no TI IPR fullerene graphs of order at most 270.

Gutman~\cite{GutmanSI} introduced stepwise irregular graphs, in which
the degrees of adjacent vertices differ by one. Dobrynin and
Sharafdini~\cite{DS} applied the stepwise condition to transmissions.
A graph $G$ is a \emph{stepwise transmission irregular graph}
(STI graph) if $|\Tr_G(u)-\Tr_G(v)|=1$ for every edge $uv\in E(G)$.
They conjectured that every STI graph of order greater than 3 has girth 4.
Al-Yakoob and Stevanovi\'c~\cite{AS} tested this conjecture on all
2-connected bipartite graphs of girth at least 6 and odd order from 9 to 23.
In their study of generalized STI graphs, Alizadeh, Klav\v{z}ar, and
Molaee~\cite{AKM} noted that the conjecture was still open.

In this paper, we present two counterexamples to the girth conjecture
for STI graphs. We also show that the sufficient conditions of Al-Yakoob
and Stevanovi\'c for obtaining an STI graph by adding a vertex to a
transmission-regular graph are necessary, and use these conditions to
construct a new infinite family of STI graphs.

\clearpage
\section{Construction of graphs of girth 6 and 8}
\label{sec:construction}

\begin{figure}[H]
\centering
\begin{minipage}{.45\linewidth}
\centering
\includegraphics[height=57.6mm,width=\linewidth,keepaspectratio]{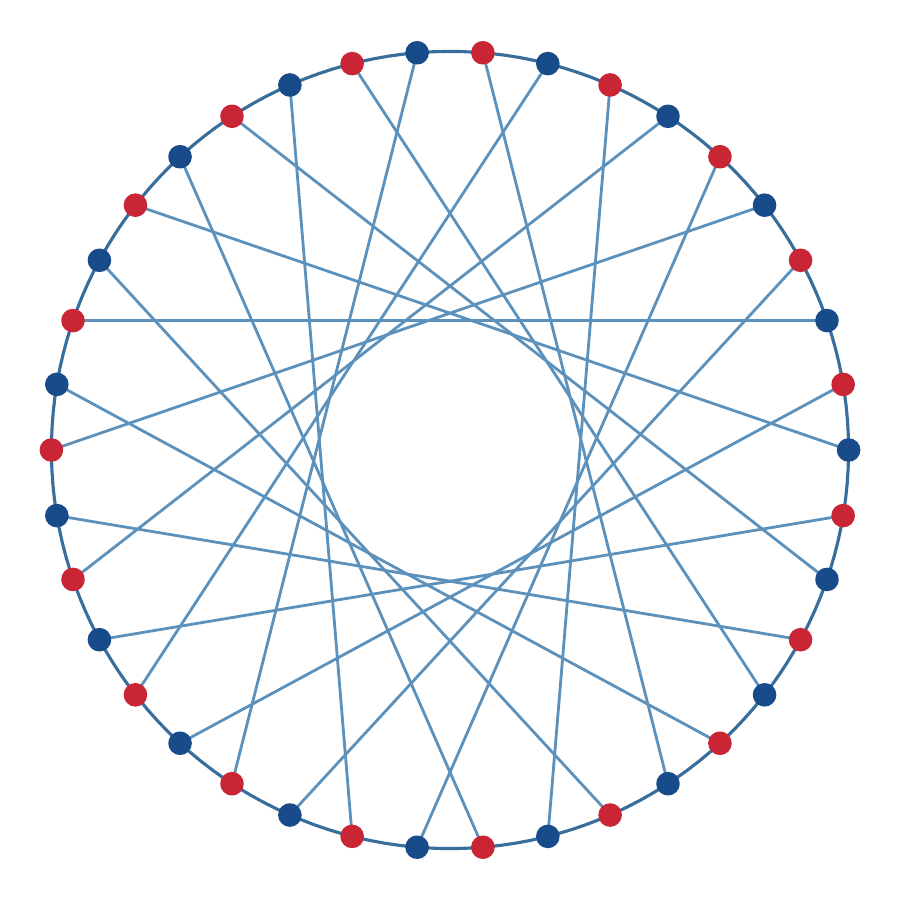}\\
\small (a)
\end{minipage}\hfill
\begin{minipage}{.54\linewidth}
\centering
\includegraphics[height=57.6mm,width=\linewidth,keepaspectratio]{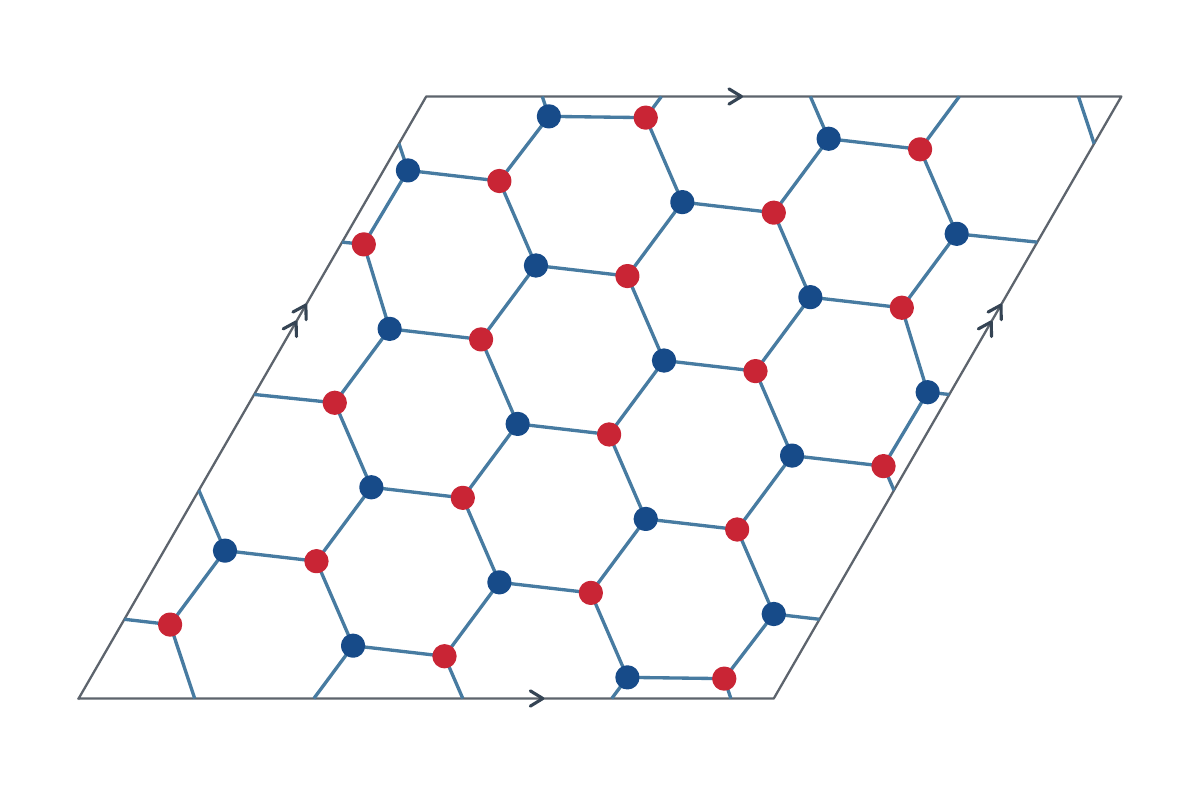}\\
\small (b)
\end{minipage}
\caption{The graph $H$: (a) a circular drawing showing its
Hamiltonian cycle; (b) a torus embedding, with arrows
marking the sides to be identified.}
\label{fig:base}
\end{figure}

Let $H$ be the connected cubic bipartite graph F038 from the
Foster census~\cite{FosterCensus}. It is arc-transitive, has girth 6
and diameter 5, and its automorphism group has order 114.
Denote the vertices in the two parts of the bipartition by $A_x$ and $B_x$,
respectively, with subscripts taken modulo 19. The neighbors of $A_x$
are $B_x$, $B_{x+1}$, and $B_{x+12}$. The edges $A_x B_x$ and
$A_x B_{x+1}$ form the Hamiltonian cycle
$B_0,A_0,B_1,A_1,\ldots,B_{18},A_{18},B_0$, and the LCF code of $H$ is $[15,-15]^{19}$.
Figure~\ref{fig:base}(a) shows the cyclic drawing of $H$, while
Figure~\ref{fig:base}(b) illustrates an embedding of $H$ on the torus.

\begin{figure}[p]
\centering
\includegraphics[width=\linewidth,height=.90\textheight,keepaspectratio]{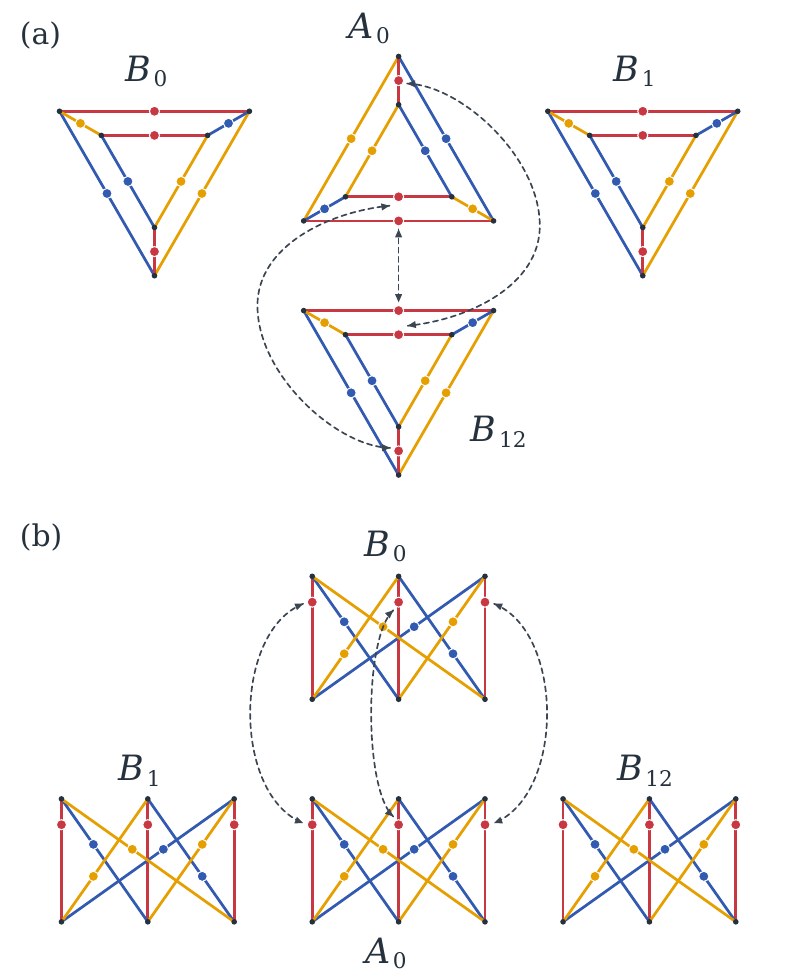}
\caption{Gluing along $A_0B_{12}$ for the prism blocks (a) and along
$A_0B_0$ for the $K_{3,3}$ blocks (b). The two vertices at the ends of
each arrow are identified.}
\label{fig:blocks}
\end{figure}

Using $H$ as the base graph, we construct two graphs by replacing each
vertex of $H$ with a new graph called a block.
In the first graph, the block is a triangular prism, while in the
second it is $K_{3,3}$. In each block, the edges are
partitioned into three perfect matchings, one red, one blue, and one
orange. In both types of blocks, every edge is subdivided by inserting
one new vertex of the same color as the edge.
Figure~\ref{fig:blocks} illustrates the construction at the vertex
$A_0$ and its three neighbors.

\textbf{Insertion of prism blocks.} In Figure~\ref{fig:blocks}(a), each prism is drawn with an inner and
an outer triangle. The three edges joining the triangles are called
rungs. In each triangle, the edge opposite a rung's endpoint
has the same color as that rung. The orange, blue, and red matchings are used to
glue the block at vertex $A_0$ to the blocks at vertices $B_0$, $B_1$,
and $B_{12}$, respectively.

\begin{figure}[H]
\centering
\begin{tabular}{@{}c@{\hspace{6mm}}c@{}}
\makebox[.472\linewidth]{\includegraphics[height=64mm,width=.472\linewidth,keepaspectratio]{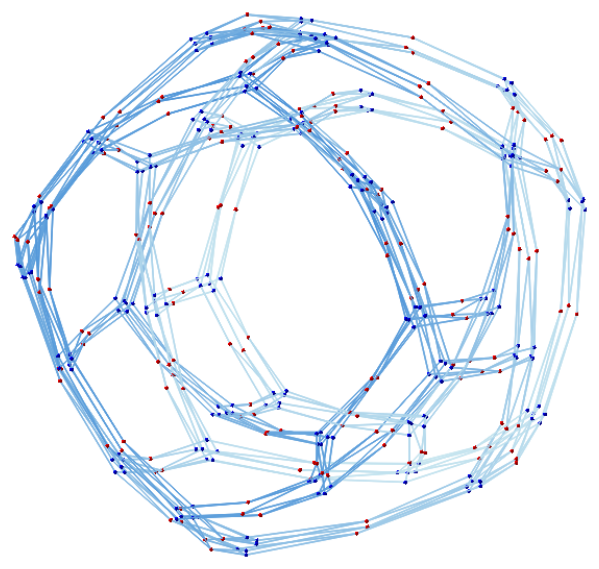}} &
\makebox[.472\linewidth]{\includegraphics[height=64mm,width=.472\linewidth,keepaspectratio]{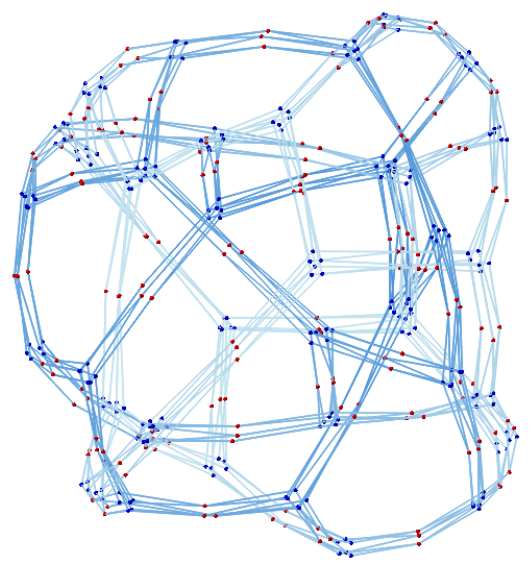}} \\[2mm]
\makebox[.472\linewidth]{\includegraphics[height=64mm,width=.472\linewidth,keepaspectratio]{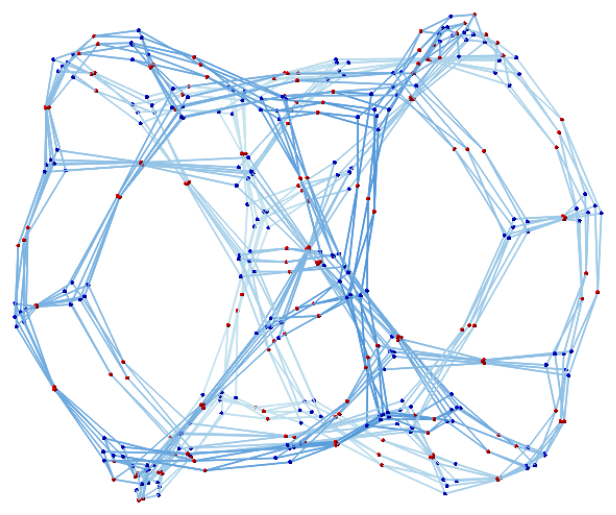}} &
\makebox[.472\linewidth]{\includegraphics[height=64mm,width=.472\linewidth,keepaspectratio]{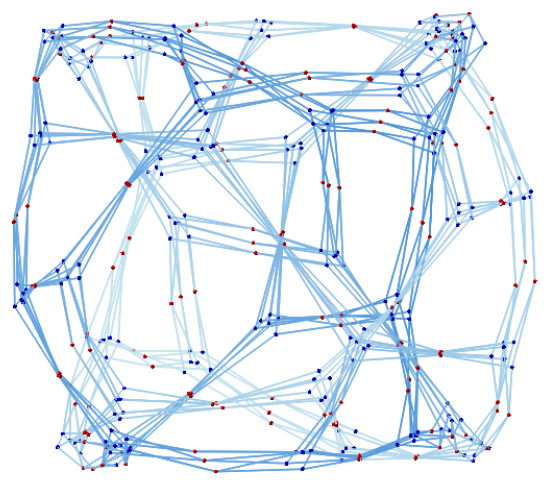}}
\end{tabular}
\caption{Two views of $G_{399}$ (top row) and $P_{399}$ (bottom row).
The right column shows the side views.
The drawings were produced using the mathematical software Maple 2022 (Maplesoft).}
\label{fig:views}
\end{figure}

Consider the red subdivision vertices in the blocks at vertices $A_0$
and $B_{12}$. The red vertex on the outer triangle of one block is
identified with that on the outer triangle of the other. The red
vertex on the rung of each block is identified with the red vertex on
the inner triangle of the other block.
The arrows in Figure~\ref{fig:blocks}(a) show which pairs of vertices
are identified. The same rule is used for the orange and blue
matchings and at every vertex $A_x$. This gives the graph $G_{399}$.
Two views of $G_{399}$ are shown in the top row of Figure~\ref{fig:views}.

\textbf{Insertion of $K_{3,3}$ blocks.} Superimpose the blocks at
vertices $B_0$, $B_1$, and $B_{12}$ in turn on the block at vertex
$A_0$, as shown in Figure~\ref{fig:blocks}(b). Identify each pair
of coinciding red subdivision vertices for $B_0$, blue ones for $B_1$,
and orange ones for $B_{12}$.
Apply the same rule at each vertex $A_x$ for its neighbors $B_x$,
$B_{x+1}$, and $B_{x+12}$.
This gives the graph $P_{399}$. Two views of $P_{399}$ are shown in the bottom
row of Figure~\ref{fig:views}.

Each of the 38 blocks contributes its 6 original vertices, and the
gluing produces three vertices for each of the 57 edges of $H$.
Thus both graphs have $6\cdot38+3\cdot57=399$ vertices.
The 18 edges of each subdivided block remain distinct, so each graph
has $18\cdot38=684$ edges.

\clearpage
\clearpage

Using breadth-first search, one can verify that the girths of the graphs
$G_{399}$ and $P_{399}$ are 6 and 8, respectively.
There are 76 shortest cycles in $G_{399}$ and 1026 in $P_{399}$.
Both graphs have diameter 10.
The vertex transmissions in both graphs are presented in Table~\ref{tab:transmissions}. In each graph, the absolute difference
between the transmissions at the ends of each of the 684 edges is 1.

\begin{table}[H]
\centering
\caption{Vertex transmissions in the graphs $G_{399}$ and $P_{399}$.}
\label{tab:transmissions}
\begin{tabular}{llrl}
\hline
Graph & Vertex type & Number & Transmissions (multiplicities) \\
\hline
$G_{399}$ & Original vertices of the prisms          & 228 & 2713 (114), 2715 (114) \\
          & Vertices obtained by identification     & 171 & 2714 (114), 2716 (57)  \\
\hline
$P_{399}$ & Original vertices of the $K_{3,3}$ blocks & 228 & 2711 (228) \\
          & Vertices obtained by identification      & 171 & 2712 (171) \\
\hline
\end{tabular}
\end{table}

In $G_{399}$, every vertex of transmission 2716 is adjacent only to
vertices of transmission 2715.
The following proposition summarizes the results of these computations.

\begin{proposition}
\label{prop:main}
The graphs $G_{399}$ and $P_{399}$ are STI graphs of girths 6 and 8,
respectively.
\end{proposition}

Symmetric drawings of both graphs, each with a shortest cycle
highlighted, are given in the Appendix.
\clearpage

\section{A new infinite family of STI graphs}
\label{sec:family}
The first infinite families of STI graphs obtained by adding a single
vertex to a vertex-transitive graph were constructed by Dobrynin and
Sharafdini~\cite{DS}. They also proposed a further family, whose STI
property was later proved by Al-Yakoob and Stevanovi\'c~\cite{AS}.
Here we construct another infinite family by the same method.

\begin{figure}[H]
\centering
{\setlength{\unitlength}{.94\linewidth}%
\begin{picture}(1,.351579)
\put(0,0){\includegraphics[width=\unitlength]{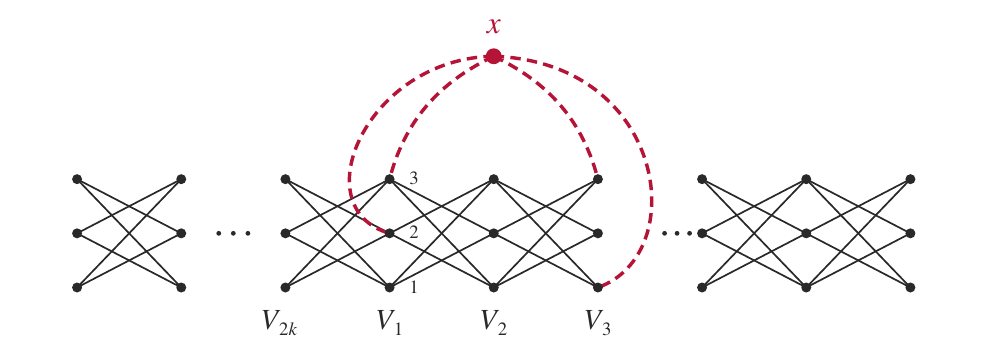}}
\put(.943,.106){\large $H$}
\put(.300,.201){\large $G_k$}
\end{picture}}
\caption{The graphs $H$ and $G_k$.}
\label{fig:layers}
\end{figure}

Let $k\ge2$. Arrange $2k$ vertical layers $V_1,\ldots,V_{2k}$ in a ring,
with three vertices in each layer and with $V_{2k}$ next to $V_1$. Label the three vertices in
each layer by $1,2,3$. Join two vertices if and only if they belong
to consecutive layers and have different labels. Denote the resulting
graph by $H$ (see Figure~\ref{fig:layers}). The graph $H$ is bipartite: one part consists of the vertices in
$V_1,V_3,\ldots,V_{2k-1}$, and the other consists of the vertices in
$V_2,V_4,\ldots,V_{2k}$.
Rotations of the ring and simultaneous permutations of the labels in
all layers act transitively on its vertices.

To obtain $G_k$, add a vertex $x$ and join it to the vertices labeled 2
and 3 in $V_1$ and to those labeled 1 and 3 in $V_3$
(see Figure~\ref{fig:layers}).

We recall a general result that we shall apply to this construction.
Let $H$ be a transmission-regular graph with common transmission $T$,
and let $G$ be obtained by joining a new vertex $x$ to the vertices
in a set $S\subseteq V(H)$. By a result of Al-Yakoob and
Stevanovi\'c~\cite[Theorem~1]{AS}, $G$ is an STI graph if the following
conditions hold:

\setcounter{enumi}{0}%
\begin{center}
\refstepcounter{enumi}\label{cond:bip}(\theenumi) $H$ is bipartite;\quad
\refstepcounter{enumi}\label{cond:distance}(\theenumi) $d_H(u,v)=2$ for any distinct $u,v\in S$;\quad
\refstepcounter{enumi}\label{cond:tx}(\theenumi) $\Tr_G(x)\in\{T,T+2\}$.
\end{center}

One way to apply these conditions to a bipartite transmission-regular
graph $H$ of order at least 2 is to add a vertex with the same
neighbors as a vertex $v$ of $H$. The new vertex and $v$ are at the same
distance from every other vertex of $H$. Since they are at distance 2
from each other, the new vertex has transmission $T+2$. The vertex $x$
in $G_k$, however, does not have the same neighbors as any vertex of $H$.
We now verify these conditions for the graph $G_k$.

\begin{proposition}
\label{prop:family}
For every $k\ge2$, the graph $G_k$ constructed above satisfies
conditions~(\ref{cond:bip})--(\ref{cond:tx}) and is therefore an STI graph.
\end{proposition}

\begin{proof}
The first two conditions follow directly from the construction of $G_k$.

\textbf{Vertex transmissions in $H$.} Fix the vertex $u$ with label $1$ in layer $V_1$ (see Figure~\ref{fig:layers}). The sum of its distances
to the vertices of $V_1$ is $4$. In each of the layers $V_2$ and $V_{2k}$,
the vertex with label $1$ is at distance $3$ from $u$, and the other
two are adjacent to $u$. Thus each layer adjacent to $V_1$ contributes $5$.

Every vertex of $V_3$ can be reached from $u$ in two steps: choose a
vertex of $V_2$ whose label differs from those of both endpoints.
If all three vertices of a layer can be reached from $u$ in $d$ steps,
then all three vertices of the next layer can be reached in $d+1$
steps. The same argument applies in the other direction around the
ring. Since each edge of $H$ joins consecutive layers, every vertex in
a layer at cyclic distance $j$ from $V_1$ is at distance $j$ from $u$
for $2\le j\le k$.
\par\newpage\noindent
For $2\le j<k$, the two layers at distance $j$ are $V_{1+j}$ and $V_{2k+1-j}$.
At distance $k$, there is only one layer, $V_{k+1}$. Hence
\[
\begin{aligned}
T=\Tr_H(u)
&=\sum_{v\in V_1}d_H(u,v)
  +\sum_{v\in V_2\cup V_{2k}}d_H(u,v)
  +\sum_{j=2}^{k-1}\,\sum_{v\in V_{1+j}\cup V_{2k+1-j}}d_H(u,v)
  +\sum_{v\in V_{k+1}}d_H(u,v)\\
&=4+2\cdot5+6\sum_{j=2}^{k-1}j+3k=3k^2+8.
\end{aligned}
\]
By vertex transitivity, this is the common transmission in $H$.

\textbf{Transmission of the vertex $x$.} Let $v$ be the vertex with
label 1 in the layer $V_2$. Compare the distances from $x$ in $G_k$
with those from $v$ in $H$. In each of $V_1$ and $V_3$, both lists of
distances are $1,1,3$ up to order. Indeed, $x$ and $v$ each have two
neighbors in each of these layers, and the remaining vertex can be
reached in three steps through $V_2$.

Now consider a layer at cyclic distance $j\ge2$ from $V_2$.
A path from $x$ first enters $V_1$ or $V_3$, so it needs at least
$j$ steps to reach the layer. From either of these two layers, the
two neighbors of $x$ together reach every vertex of the next layer
in one more step. Continuing along the ring as above, every vertex
of the layer at cyclic distance $j$ is at distance $j$ from both
$x$ and $v$.
In $V_2$, the distances are $2,2,2$ from $x$ and $0,2,2$ from $v$.
Hence $\Tr_{G_k}(x)=T+2=3k^2+10$.

Thus $G_k$ is an STI graph of order $6k+1$ and girth 4.
\end{proof}

Table~\ref{tab:family} gives parameters of graphs $G_k$ for $k=2,3,4,5,106,200$.

\begin{table}[H]
\centering
\caption{Selected graphs $G_k$ of the constructed family.}
\label{tab:family}
\begin{tabular}{rrrrrrrr}
\hline
$k$ & $|V(G_k)|$ & $|E(G_k)|$ & $\operatorname{diam}(G_k)$ & $\min_v\Tr_{G_k}(v)$ & $\max_v\Tr_{G_k}(v)$ & $\Tr_{G_k}(x)$ & $T$ \\
\hline
2 & 13 & 28 & 3 & 21 & 23 & 22 & 20 \\
3 & 19 & 40 & 3 & 36 & 38 & 37 & 35 \\
4 & 25 & 52 & 4 & 57 & 60 & 58 & 56 \\
5 & 31 & 64 & 5 & 84 & 88 & 85 & 83 \\
106 & 637 & 1276 & 106 & 33717 & 33822 & 33718 & 33716 \\
200 & 1201 & 2404 & 200 & 120009 & 120208 & 120010 & 120008 \\
\hline
\end{tabular}
\end{table}

Since adding the vertex $x$ does not shorten distances between vertices of $H$,
each vertex $v$ of $H$ has transmission $T+d_{G_k}(v,x)$ in $G_k$. The distances from $x$ to $V(H)$ range from 1 to
$\max\{3,k\}=\operatorname{diam}(G_k)$, and $\Tr_{G_k}(x)=T+2$ lies between
the extreme transmissions. The difference between the maximum and minimum
transmissions is $\operatorname{diam}(G_k)-1$.
At $k=106$, the base graph $H$ is \texttt{AT4val[636,4]} in the
census of tetravalent arc-transitive graphs~\cite{PSV13,PSV15}.

We now show that the sufficient conditions~(\ref{cond:bip})--(\ref{cond:tx}) are also necessary.

\begin{proposition}
\label{prop:extension}
Let $G$ be obtained from a transmission-regular graph $H$ by joining
a new vertex $x$ to the vertices in a set $S\subseteq V(H)$.
If $G$ is an STI graph, then conditions~(\ref{cond:bip})--(\ref{cond:tx}) hold.
\end{proposition}

\begin{proof}
Suppose that $G$ is an STI graph. The parity of the vertex transmissions gives a bipartition of $G$, since
adjacent vertices have transmissions of opposite parity. Thus $H=G-x$ is bipartite, and all neighbors of $x$ lie in the same part of $H$.

Let $a$ and $c$ be two distinct neighbors of $x$ that are not at distance 2
in $H$. Since they lie in the same part of the bipartition of $H$,
their distance is even and $d_H(a,c)\ge 4$.
Let $b$ be the next vertex after $a$ on a shortest path from $a$ to $c$
in $H$. Compare the transmission differences on the edge $ab$ in $H$
and in $G$. We have
\[
\begin{aligned}
\Tr_H(b)-\Tr_H(a)
&=\sum_{z\in V(H)}\bigl(d_H(b,z)-d_H(a,z)\bigr)=0,\\
\Tr_G(b)-\Tr_G(a)
&=\sum_{z\in V(H)}\bigl(d_G(b,z)-d_G(a,z)\bigr)
  +d_G(b,x)-d_G(a,x).
\end{aligned}
\]
The first difference is zero because $H$ is transmission-regular.
The distances from any vertex $z\in V(H)$ to the ends of the edge $ab$
have opposite parity in both $H$ and $G$. Since these distances differ
by at most one, every summand in each sum over $V(H)$ is $1$ or $-1$.

If the summand for $G$ is $1$, it is at least as large as the
corresponding summand for $H$, which is either $1$ or $-1$. It remains to consider vertices $z$ that
are closer to $b$ than to $a$ in $G$. If a shortest path from $z$ to $b$ in $G$ passed through $x$, its segment
from $x$ to $b$ would consist of two edges, since $d_G(x,b)=2$.
Following that path from $z$ to $x$ and then taking the edge $xa$
gives
\[
d_G(z,a)\le d_G(z,b)-1,
\]
contrary to $d_G(z,b)<d_G(z,a)$. Thus a shortest path from $z$ to $b$
lies entirely in $H$, and
\[
d_H(z,b)=d_G(z,b)<d_G(z,a)\le d_H(z,a).
\]
The summand in the sum for $H$ is therefore also $-1$. Thus none of the summands indexed by $V(H)$ decreases.

For $z=c$, the chosen shortest path in $H$ gives
$d_H(b,c)=d_H(a,c)-1\ge3$. Then the summand in $H$ is $-1$ and $bc$ is
not an edge of $G$. A path of length two from $b$ to $c$ is also
impossible, since they lie in opposite parts of the bipartition. The paths $a,x,c$
and $b,a,x,c$ give $d_G(a,c)=2$ and $d_G(b,c)=3$, respectively.
The summand for $c$ is therefore $3-2=1$ in $G$, an increase of $2$.

The additional term $d_G(b,x)-d_G(a,x)$ equals $2-1=1$. Comparing the two displayed sums now gives
$\Tr_G(b)-\Tr_G(a)\ge 0+2+1=3$, contrary to the STI condition on the edge $ab$. Thus any two distinct neighbors
of $x$ are at distance 2 in the graph $H$.

Any two-edge segment through $x$ in a path between vertices of $H$ can then be replaced by a path of length $2$ in $H$. Thus adding a vertex $x$ does not change the distance between any two vertices of $H$. Every neighbor of $x$ then has transmission $T+1$ in $G$. The STI property on an edge incident with $x$ therefore gives $\Tr_G(x)\in\{T,T+2\}$.
\end{proof}

\section{Conclusion}
We disprove the girth conjecture for stepwise transmission irregular
graphs by constructing two graphs on 399 vertices, one of girth 6 and
the other of girth 8. Both are built from the same cubic graph, using
copies of a triangular prism in the first case and copies of $K_{3,3}$ in the
second. The graph of girth 8 is listed as \texttt{LAT34[399,2]} in
Poto\v{c}nik's catalogue of locally arc-transitive graphs with
vertex degrees 3 and 4~\cite{P,PCensus}.
We also construct a new infinite family of STI graphs by adding a vertex
to vertex-transitive graphs. The
construction uses the sufficient conditions of Al-Yakoob and
Stevanovi\'c, which we show are also necessary for transmission-regular
base graphs.
The constructed counterexamples are available from the author upon request.

\section{Acknowledgment}
This work was supported by the state contract of the Sobolev Institute
of Mathematics (project FWNF-2026-0011).

\section{Declaration of generative AI use}
ChatGPT (OpenAI) was used to assist with mathematical discussions,
computational searches, verification, and preparation of the manuscript.
The author reviewed and revised the material and takes full
responsibility for the final content.

\clearpage
\appendix
\section*{Appendix}
In both drawings, red and dark blue distinguish the two parts of the
bipartition. The drawings use a common layout.

\begin{figure}[H]
\centering
\includegraphics[width=.98\linewidth,height=.83\textheight,keepaspectratio]{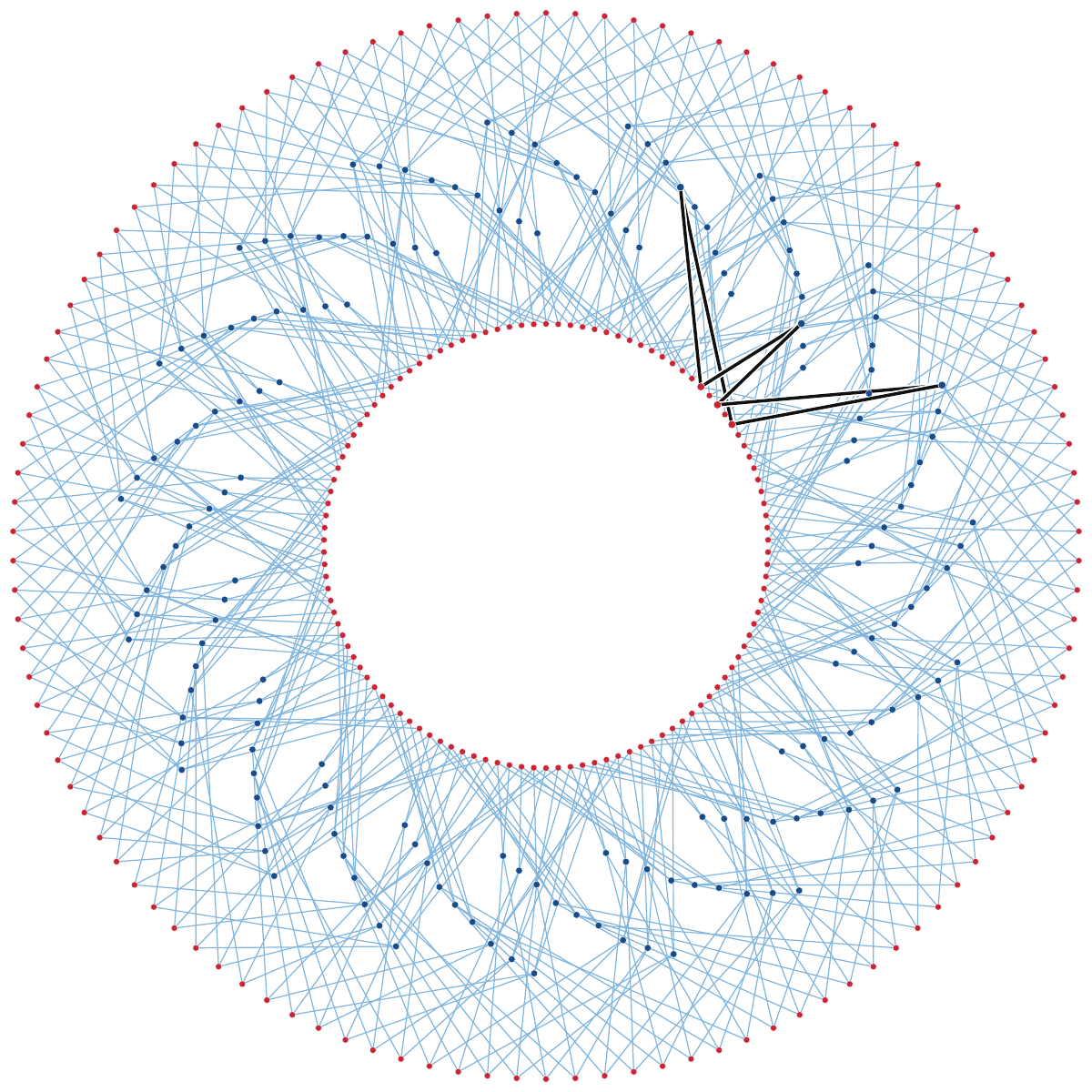}
\caption{A symmetric drawing of $G_{399}$, with a 6-cycle highlighted in black.}
\label{fig:prism-rotational}
\end{figure}

\clearpage
\begin{figure}[H]
\centering
\includegraphics[width=.98\linewidth,height=.9\textheight,keepaspectratio]{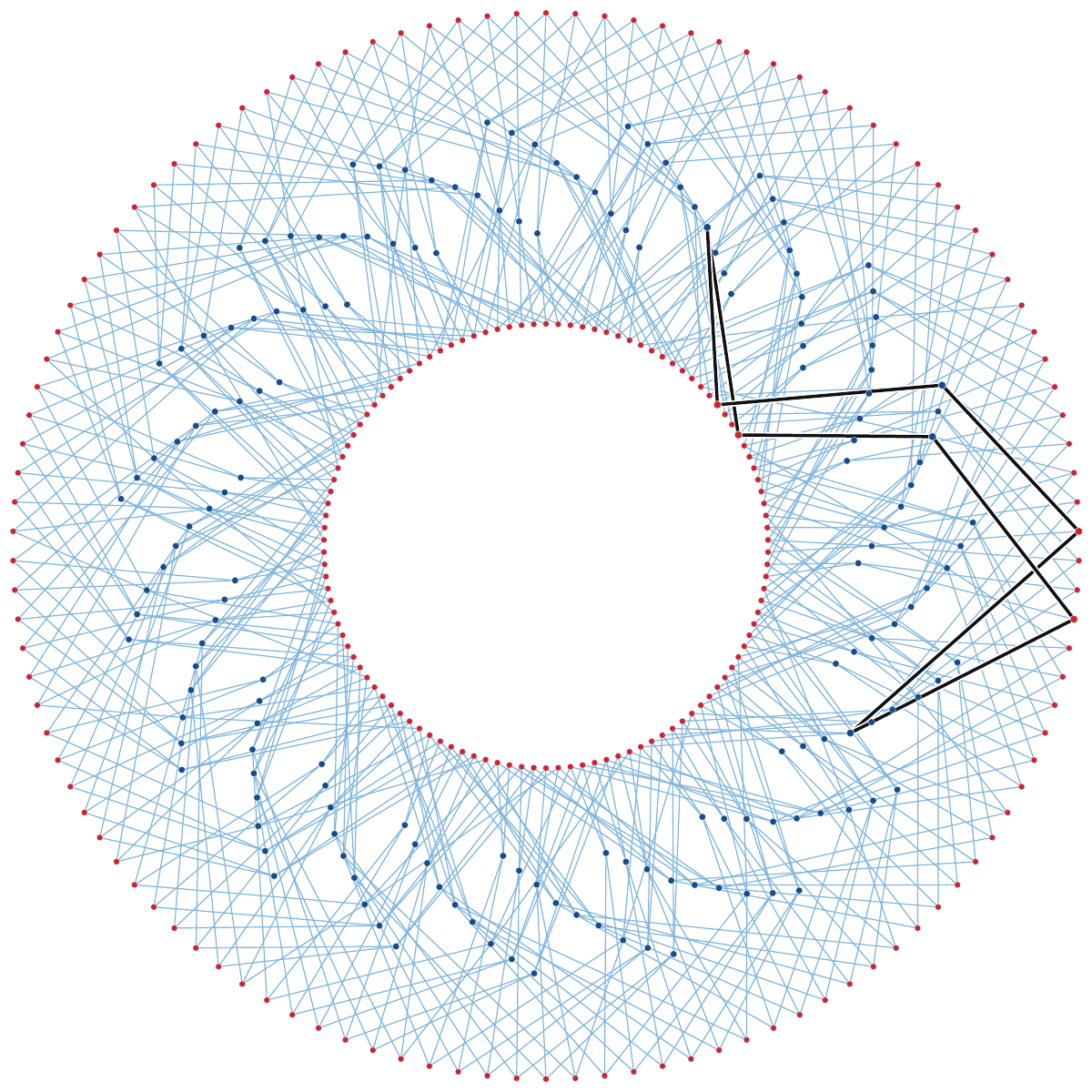}
\caption{A symmetric drawing of $P_{399}$, with an 8-cycle highlighted in black.}
\label{fig:k33-rotational}
\end{figure}
\end{document}